\documentclass[a4paper,12pt]{article}
\usepackage{amsmath,amssymb,amsthm,graphics,latexsym,amsfonts}
\usepackage{fancyhdr}
\usepackage{graphics}
\usepackage{booktabs,amssymb}
\newcommand{\one}{\mathbf 1}
\title{\Large Regular bipartite counterexamples to Zaker's conjecture on the Grundy number\thanks{The work was supported by the Youth Fund Project of Lanzhou Jiaotong University (No. 1200061328), NSFC (No. 12661072, No. 12601667)}}
\author{ {Tao Wang}\\
\small  Institute of Applied Mathematics, Lanzhou Jiaotong 
University \\ \small  Lanzhou, Gansu 730070, P.R.China \\
{Baoyindureng Wu \footnote{Corresponding author.
Email: baoywu@163.com (B. Wu) }}\\
\small College of Mathematics and System Sciences, Xinjiang
University \\ \small  Urumqi, Xinjiang 830046, P.R.China  \\}
\date{}

\newtheorem{theorem}{Theorem}[section]
\newtheorem{lemma}[theorem]{Lemma}
\newtheorem{corollary}[theorem]{Corollary}
\newtheorem{conjecture}[theorem]{Conjecture}
\newtheorem{proposition}[theorem]{Proposition}

\usepackage{indentfirst}

\begin{document}
\maketitle

{\small \noindent{\bfseries Abstract} A coloring of a graph
$G=(V,E)$ is a partition $\{V_1, V_2, \ldots, V_k\}$ of $V$ into
independent sets or color classes. A vertex $v\in V_i$ is a Grundy
vertex if it is adjacent to at least one vertex in each color class
$V_j$ for every $j<i$. A coloring is a Grundy coloring if every
vertex is a Grundy vertex, and the Grundy number $\Gamma(G)$ of a
graph $G$ is the maximum number of colors in a Grundy coloring.
Zaker conjectured that $\Gamma(G)\geq \delta(G)+1$ for every graph with no induced $C_4$, where $\delta(G)$ is the minimum degree of $G$. We prove that, for every sufficiently large integer $r$,
there is a connected $r$-regular bipartite graph of order less than 512$r^2$ with $\Gamma(G)=O(r/ \log r)$ and with no $C_4$. This also disproves the regular conjecture of Gastineau,
Kheddouci and Togni. We retain edges independently in the incidence graph of a biaffine
plane. A counting argument bounds the Grundy number of every subgraph of the resulting
graph at once, and a cut estimate gives a spanning regular factor. At degree five we prove a
positive result for girth at least eight. 

\section {\large Introduction}
All graphs considered in this paper are finite and simple. Let
$G=(V,E)$ be a finite simple graph with vertex set $V$ and edge set
$E$, $|V|$ and $|E|$ are its {\it order} and {\it size},
respectively. As usual, $\delta(G)$ and $\Delta(G)$ denote the
minimum degree and the maximum degree of $G$, respectively. A set
$S\subseteq V$ is called a {\it clique} of $G$ if any two vertices
of $S$ are adjacent in $G$. The clique number of $G$,
denoted by $\omega(G)$, is the cardinality of a maximum clique of
$G$. 
A {\it $k$-coloring} of $G$ is a
mapping $c: V\rightarrow \{1,\ldots, k\}$, such that $c(u)\neq c(v)$ for any
adjacent vertices $u$ and $v$ in $G$.  The {\it chromatic number}  $\chi(G)$ of
$G$ is the minimum integer $k$ for which $G$
has a $k$-coloring. A $k$-coloring $c$ is called a {\it Grundy $k$-coloring} of $G$ is a
$k$-coloring of $G$ such that each vertex is colored by the smallest
integer which has not appeared as a color of any of its neighbors.
The {\it Grundy number} $\Gamma(G)$ is the largest integer $k$, for
which there exists a Grundy $k$-coloring of $G$.
It is clear that for a graph $G$,
$\omega(G)\leq \chi(G)\leq \Gamma(G) \leq \Delta(G)+1.$

The Grundy number was first named by Christen and Selkow \cite{Chr}
in 1979. The study of Grundy number dates back to 1930s when Grundy
\cite{Gru} used it to study kernels of directed graphs.
Zaker \cite{Zak05} proved that determining the Grundy
number of the complement of a bipartite graph is NP-hard.
Grundy number was also studied under
the name of first-fit chromatic number, see \cite{Chang2012, Kie} for instance.
In 1982, Cockayne and Thomason
\cite{Coc} established that proved that
$\Gamma(G)+\Gamma(\overline{G})\leq \lfloor\frac {5n+2} 4\rfloor$
for a graph $G$ of order $n\geq 10$, which was rediscovered by F\"{u}redi
et al. \cite{Furedi2008} in 2008.  
Zaker and Soltani \cite{Zak15} proved that for every $t\geq2$ there
exists a real number $c>0$ such that in every graph $G$ on $n$
vertices and without cycles of length $2t$, any Grundy coloring of
$G$ uses at most $cn^{\frac{1}{t}}$.
Effantin and Kheddouci \cite{Eff} gived bounds for the Grundy number of some
graphs and cartesian products of graphs. 
Zaker \cite{Zak06} showed that for a graph $G$, $\Gamma(G)=2$ if and
only if $G$ is a complete bipartite graph. Zaker and Soltani \cite{Zak15} showed that for any integer
$k\geq 2$, the smallest triangle-free graph $B_k$ of Grundy number $k$ has
$2k-2$ vertices, where $B_k$ is the graph obtained from $K_{k-1,k-1}$
deleting a matching of cardinality $k-2$. This was extended to the following theorem by Tang, Wu, Hu and Zaker. 



\begin{theorem} [Tang, Wu, Hu, Zaker \cite{Tang2017}] For a graph $G$ of order $n\geq 1$,
$\Gamma(G)\leq\frac{n+\omega(G)}{2}.$ In particular, for an 
connected triangle-free graph of order $n\geq 2$, 
$\Gamma(G)=\frac{n+2}{2}$ if and only if $G\cong B_{\frac{n+2}{2}}
$.
\end{theorem}

More bounds on Grundy number in terms of various other parameters of graphs can be found in 
\cite{Aste2010, Balakrishnan2013, Eff, Zak05, Zak07}. The following is one of the most arractive conjecture on Grundy number of graphs.

\begin{conjecture} [Zaker \cite{Zaker2018}] If $G$ has no induced $C_4$, then $\Gamma(G)\geq \delta(G)+1$.
\end{conjecture} 

Zaker \cite{Zaker2018} verified the conjecture for chordal graphs, for complements of bipartite graphs subject to the induced-cycle hypothesis, and for minimum degree at most three. 
Gastineau, Kheddouci and Togni \cite{Gastineau2014} studied
the family of $r$-regular graphs with $\Gamma(G)=r+1$ and posed the following conjecture.

\begin{conjecture} [Gastineau, Kheddouci and
Togni \cite{Gastineau2014}] For any integer $r\geq 1$, every $C_4$-free
$r$-regular graph has Grundy number $r+1$.
\end{conjecture}

We disprove of the above two conjectures by showing the following theorem. Note that in a bipartite graph every $C_4$ is induced.

\begin{theorem}
For every sufficiently large integer $r$, there exists a connected $r$-regular bipartite
graph $G_r$ of order $n$ with no $C_4$ such that $n<512r^2$ and $\Gamma(G_r)=O(r/ \log r)$. 
In particular, $\Gamma(G_r)/\delta(G_r)\rightarrow 0$ as $r \rightarrow  \infty$. 
\end{theorem}

For large $r$, the bound in Theorem 1.4 is smaller than $r=\delta(G_r)$, contradicting both
conjectures. Zaker \cite{Zaker2018} also proved that $\Gamma(G)$ tends to infinity with $\delta(G)$ over the entire class of graphs without an induced $C_4$. Theorem 1.4 shows how far the growth can fall below the proposed linear bound. A related extremal result of F\"{u}redi, Gy\'{a}rf\'{s}s, S\'{a}rk\"{o}zy and Selkow \cite{Furedi2008} gave
$(2 + o(1))k^2$ as the smallest order of a $C_4$-free bipartite graph with Grundy
number $k$. Here we prescribe the degree and seek a graph with small Grundy number. The
quadratic order in Theorem 1.4 is optimal up to a constant factor. Indeed, in an $r$-regular
bipartite graph without a $C_4$, the $r(r-1)$ walks of length two from a vertex that do not
backtrack have distinct endpoints in its own part.

\section {\large An upper bound that holds for all subgraphs}

Wenger \cite{Wenger1991} introduced the following balanced bipartite graph $H_q$ with no short even cycles, wich led to its spectral aspect of study in \cite{CLL}. Let $q$ be a prime power and set $N=q^2$. The two parts $X$ and $Y$ of $H_q$ are copies of the field $\mathbb{F}_q^2$ of $q$ elements. 
Regard $X$ as points and $Y$ as the nonvertical lines (not a form of like $x=1$) of the affine plane, two vertices $(x, y)$ and $(m, b)$ are adjacent if and only if $y=mx + b$.
For a fixed point, each slope $m$ determines one intercept $b=y-mx$.
For a fixed line, each $x$ determines one value of $y$.
Thus every vertex has degree $q$.

\vspace{2mm} \noindent {\bf Example.} In $\mathbb F_3=\{0,1,2\}$, a line through $(1,1)$ satisfies $b=1-m$. The three choices of slope give all the neighbors of $(1,1)$.\par
\smallskip
{\centering\small
\begin{tabular}{@{}ccc@{}}
\toprule
Slope $m$ & Intercept $b$ & Equation\\
\midrule
$0$ & $1$ & $y=1$\\
$1$ & $0$ & $y=x$\\
$2$ & $2$ & $y=2x+2$\\
\bottomrule
\end{tabular}\par}

\vspace{2mm} Two distinct points lie on at most one common line, so $H_q$ has no
$C_4$. Let $R_q(p)$ be the spanning subgraph of $H_q$ obtained by retaining each edge independently with
probability $p$.

\begin{lemma} Let $0<p<1$, let $t\geq 1$ and $k\geq t+3$ be integers, and put
$h=1+\binom{k-t-1}{2}$ 
If $h\leq N$, then the probability that some subgraph $F\subseteq R_q(p)$ has $\Gamma(F)\geq k$ is at most \begin{equation} 2 \binom {N}h (t+1)^N exp[-ht(1-p)^{q/t}]. \end{equation}
If $h > N$, the event is impossible.
\end{lemma} 
\begin{proof} Suppose such an $F$ admits a Grundy coloring using at least $k$ colors. Take a vertex
$v$ of color $k$, first in $X$. For each $j$ from $t+1$ to $k-1$, choose a neighbor $w_j$ of $v$ having
color $j$. For each $i$ with $t<i<j$, choose a neighbor $u_{ji}$ of $w_j$ having color $i$. These vertices differ from $v$. For fixed $j$ their colors distinguish them. For distinct values of $j$ an equality would give a four-cycle through $v$. Thus the vertices $u_{ji}$ together with $v$ form an $h$-element set $S\subseteq X$. Each vertex of $S$ must have a retained edge to each of the first $t$ color classes in $Y$.

Encode these classes by a map $\phi : Y \rightarrow \{0, 1, \cdots, t\}$, assigning 0 to all other vertices of $Y$, including vertices outside $F$. Fix $S$ and $\phi$. For $x\in S$, let $a_i=|N_{H_q}(x)\cap \phi^{-1}(i)|$. The $t$ groups
of possible edges at $x$ are disjoint and $\sum_{i} a_i \leq q$. Hence the probability that $x$ meets every class is at most
$$ \Pi_{i=1}^t(1-(1-p)^{a_i})\leq exp[-\sum_{i=1}^t(1-p)^{a_i}]\leq exp[-t(1-p)^{q/t}],$$
where the last estimate follows from the arithmetic-geometric mean inequality. Distinct vertices
in $S$ use disjoint sets of edges, even when they have a common neighbor. Multiplication
over $S$ and a union bound over $S$ and $\phi$ give (1), including a factor of two for the choice
of part containing $v$. Only the required retained edges entered the calculation, so it covers
arbitrary edge deletions in $F$.
\end{proof} 

The same estimate gives a numerical order bound of Zaker's conjecture without requiring regularity. 

\begin{corollary} With probability tending to one as $q \rightarrow \infty$, every subgraph $F$ of $R_q(1/2)$ satisfies $\Gamma(F)<2\lceil \frac {2q} {\log_2 q}  \rceil+2$. 
\end{corollary}

\begin{proof} Take $t=\lceil \frac {2q} {\log_2 q} \rceil$ and $k=2t+2$. Then $h=1+\binom{t+1}{2}$
and $2^{-\frac q t}\geq q^{-\frac 1 2}$. The negative exponent in (1) has magnitude $\Omega(\frac{q^{\frac 5 2}} {(\log q)^3})$. The logarithm of its prefactor is $O(q^2 \log q)$, by $\binom{t+1}{2}\leq 2^N$. Their ratio in magnitude tends to infinity.
\end{proof}

The same estimate gives a numerical order bound for Zaker’s conjecture without requiring
regularity.

\begin{proposition}
There is a $C_4$-free bipartite graph of order 536870912 with $\delta(G)\geq 11520$ and $\Gamma(G)\leq 11519$.
\end{proposition}

\begin{proof} Use $q=2^{14}$, $p=\frac 3 4$, $t=8192$ and $k=11520$. Then $N=2^{28}$, $t(1-p)^{\frac q t}=512$ and
$h =1+\binom{3327}{2}$. Since $2(t + 1)< e^{10}$ and 
$512h>10.5N$, (1) is less than $2e^{-\frac N 2}$. Every degree
is binomial with mean 12288. Hoeffding's inequality \cite{Hoeffding1963} bounds the probability of a degree below 11520 at any specified vertex by $exp(-\frac {2\times 768^2} q)=e^{-72}$. The sum $2e^{-\frac N 2}+2Ne^{-72}$
is less than one. A realization avoiding both events has the asserted properties. 
\end{proof}

\section{\large Regular factors of the random incidence graphs}

Write $e_G(A,C)$ for the number of edges of a bipartite graph $G$ between $A\subseteq X$ and $C\subseteq Y$. Let $M$ be the $N\times N$ incidence matrix of $H_q$ with rows indexed by $X$ and columns indexed by $Y$, where $M_{P,L}$ is $1$ if $P$ lies on $L$ and $0$ otherwise. Since $H$ is $q$-regular,
the incidence matrix $M$ of $H_q$ has row sums and column sums $q$. Group the points by first
coordinate. Two distinct points in different groups determine one nonvertical line, and two in
the same group determine none. Thus, with $J$ the all-ones matrix and $J_q$ its $q$-by-$q$ version,
$MM^T=qI+J-diag(J_q,\ldots, J_q)$.
With $\one$ denoting the all-ones vector on the relevant side, regularity gives
$$M\one=q\one,\qquad M^{T} \one=q\one.$$

For any $v\in \one^{\bot}$, 
$$ ||{M^T v}||^2_2=v^T MM^T v
 =q{||v||}_2^2-\sum_{t\in F}\left(\sum_{P\in X_t} v_P\right)^2\leq q{||v||}_2^2. \quad(*)$$
Let $\one_A\in\mathbb R^X$ and $\one_C\in\mathbb R^Y$ be the indicator vectors of $A$ and $C$.
The product $\one_A^T M\one_C$ sums precisely the entries in the selected rows and columns, giving
\[
 e_{H_q}(A,C)=\one_A^T M\one_C
 =\sum_{P\in A}\sum_{L\in C}M_{P,L}.
\]

Define  $f=\one_A-\frac aN\one, g=\one_C-\frac cN\one$.
Since $\one^T f=a-(a/N)N=0$ and similarly $\one^T g=0$, both vectors have mean zero.
Inserting the decompositions of the indicators gives
$$\one_A^T M\one_C
 =\left(f+\frac aN\one\right)^{T} M
   \left(g+\frac cN\one\right)\\
 =f^T Mg+\frac cN f^T M\one
     +\frac aN\one^T Mg+\frac{ac}{N^2}\one^T M\one.$$
the middle two terms vanish and $\one^T M\one=qN$.
Hence
$e_{H_q}(A,C)-\frac{qac}{N}=f^T Mg,$
where the constant part accounts for exactly the uniform benchmark. 
For the norms, $f$ takes the value $1-a/N$ on $A$ and $-a/N$ on its complement. Thus
$
||f||_2^2=a\left(1-\frac aN\right)^2+(N-a)\left(\frac aN\right)^2
 =a\left(1-\frac aN\right),
||g||_2^2=c\left(1-\frac cN\right).$
Combining Cauchy--Schwarz with the bound $(*)$ gives
$$
 |\langle M^T f,g\rangle|
 \leq ||M^T f||_2 ||g||_2\\
 \leq \sqrt q\,||f||_2\,||g||_2\\
 =\sqrt{qac\left(1-\frac aN\right)\left(1-\frac cN\right)}
 \leq \sqrt{qac},$$
and hence
\begin{equation}  |e_{H_q}(A,C)-\frac{qac} N|\leq \sqrt{qac}. 
\end{equation}

Recall that the sum $S=\sum_{i=1}^n Y_i$ of independent $[0,1]$-valued random variables, Hoeffding’s one-sided tail bound \cite{Hoeffding1963} states
\[
\mathbb{P}\big(S \le \mathbb{E}[S] - t\big) \le \exp\left(-\frac{2t^2}{n}\right),\quad t>0.
\]

\begin{lemma} With probability tending to one, 
$R=R_q(\frac 1 2)$ contains a spanning $r$-regular
subgraph of $H_q$ for each integer $1\leq r\leq \frac q 8$. 
\end{lemma}
\begin{proof}

We establish two simultaneous properties of $R$. First, $\delta(R)\geq \frac {9q} {20}$ with probability
tending to one, by Hoeffding’s inequality and a union bound over $2N$ vertices. Second, with
probability tending to one, 
\begin{equation} e_R(A,C)\geq \frac {qac} N\geq \sqrt{qac}\qquad (a,c \geq \frac {N} 4). \end{equation}

Since the random subgraph $R\subseteq H_q$ by retaining each edge of $H_q$ independently with probability $p=\tfrac 1 2$, we have
$\deg_R(v)=\sum_{i=1}^{q} X_i$,
where each $X_i\in\{0,1\}$ are independent Bernoulli$(1/2)$ indicator random variables for survival of the incident edges. Thus $\mathbb{E}\big[\deg_R(v)\big] = \frac 1 2 q$.
Apply this to $S=\deg_R(v)$, $n=q$. We want to bound the event $\deg_R(v)< \tfrac{9}{20}q$.
Compute the deviation from expectation:
\[
t = \mathbb{E}[\deg_R(v)]-\frac{9}{20}q
=\frac{q}{2}-\frac{9}{20}q
=\frac{q}{20}.
\]
Substitute into Hoeffding’s inequality:
\begin{equation*}
\mathbb{P}\left(\deg_R(v)\le \frac{9}{20}q\right)
\le \exp\left(-\frac{2\,t^2}{q}\right) \\
\approx \exp\left(-\frac{2\cdot (q/20)^2}{q}\right)
= \exp\left(-\frac{q}{200}\right).
\end{equation*}
Thus for any fixed vertex $v$, the probability its degree falls below $\tfrac{9}{20}q$ is exponentially small in $q$.
We bound the probability that \emph{any} vertex has degree less than $\tfrac{9}{20}q$. There are $2N$ vertices in total. By the union bound:
\begin{equation*}
\mathbb{P}\Big(\exists\,v\in V(R): \deg_R(v)<\tfrac{9}{20}q\Big)
\le \sum_{v\in V(R)} \mathbb{P}\Big(\deg_R(v)<\tfrac{9}{20}q\Big) \\
\le 2N\cdot \exp\left(-\frac{q}{200}\right).
\end{equation*}
Since $N=q^2$,
$\mathbb{P}\Big(\delta(R)\ge \frac{9}{20}q\Big) \to 1$
as $q \to\infty$. 
 
\vspace{2mm}
Indeed, (2) gives $m=e_{Hq}(A,C)\geq (1-4/\sqrt{q})qac/N\geq 3qac/(4N)$ for large $q$. The number of
retained edges has distribution $Bin(m, 1/2)$, and the probability of observing fewer than $m/3$
is at most $e^{-m/18}$. There are at most $4^N$ pairs $(A,C)$, and $m\geq 3qN/64$ for every such pair
in the specified size range. This proves (3).

Fix a realization with these properties. The bipartite factor criterion requires
\begin{equation} e_R(A, Y\setminus B)\geq r(a-b) \qquad (A \subseteq  X, B\subseteq Y, a=|A|, b=|B|). \end{equation}
In fact, give the arcs from a source to $X$ and from $Y$ to a sink capacity $r$, and direct the
edges from $X$ to $Y$ with capacity one. The cut with source-side vertex sets $A,B$ has capacity
$r(N-a) + e_R(A, Y\setminus B) + rb$. Thus (4) gives an integral flow of value $rN$, whose unit edges
form the desired factor.
It suffices to check $a>b$. For $a\leq N/4$, (2) gives $e_R(A,B)\leq (q/4 +\sqrt{q})a$. Consequently,
$$e_R(A, Y\setminus B)\geq (9q/20-q/4-\sqrt{q})a\geq (q/8)a\geq r(a-b)$$
for all sufficiently large $q$. If $c=N-b\leq N/4$, use the same argument with parts interchanged,
$Y\setminus B$ in place of $A$, and $X\setminus A$ in place of $B$. The size difference is again $a-b$. Finally, if
$a, c \geq N/4$, then $ac/N-(a-b) = b(1-a/N)\geq  0$, so (3) gives (4).
\end{proof}

\noindent{\bf Proof of Theorem 1.1.} Choose the smallest power of two $q\geq 8r$. Then $8r\leq q < 16r$. For
sufficiently large $r$, Corollary 2.2 and Lemma 3.1 hold together with positive probability. Take
one connected component $G_r$ of a spanning $r$-factor. It is bipartite, $C_4$-free, and $r$-regular. It
has at most $2q^2<512r^2$ vertices. The simultaneous bound applies directly to this component
and gives $\Gamma(G_r)=O(r/ \log r)$.

\section{\large Graphs with minimum degree at least 5}

For a graph of maximum degree five, a six-color certificate determines the Grundy number
exactly. The condition that the girth is at most seven, taken alone, allows $K_{5,5}$, which has girth
four and Grundy number two. Indeed, in any first-fit order, vertices in the part containing
the first vertex always get color one, and those in the other part get color two. The next
result applies even to graphs with vertices of degree greater than five.

\begin{theorem} For a graph $G$ of girth at least 8, if $\delta(G)\geq 5$, then $\Gamma(G)\geq 6$. In particular, every 5-regular graph of girth at least 8 has Grundy number 6.
\end{theorem}

\begin{proof} Let $T$ consist of two copies of the rooted tree with edges
$$oa, ob, bc, od, de, df, fg,$$
joined by the edge $oo'$ between their roots. Primes denote vertices of the second copy. Embed
the central edge and choose the children at each vertex distinctly, avoiding the parent. The
minimum degree permits these choices. The map is injective because the path between two
vertices with equal image would give a closed walk of length at most seven with no immediate
reversal in its interior, hence a cycle of length at most seven. An extra edge could only join
vertices at tree distance seven, and the only such pair is $g, g'$. Choose g last. Of the at least
four neighbors of $f$ other than $d$, at most one is adjacent to $g'$, since $f$ and $g'$ have at most
one common neighbor. Thus $T$ can be chosen induced.
In both copies give $a, c, e, g$ color one, give $b, f_4$ color two and give d color three. Give
$o, o'$ colors four and five, respectively. This colors $T$ with five Grundy colors. To shift every
color up by one, we construct an independent set outside $T$ meeting the neighborhood of each
vertex in $T$.

For $x\in  V (T)$, let $L(x)= N_G(x)\setminus V(T)$. A conflict between two lists is an edge with one
end in each. A conflict for $x, z$ gives an $x, z$-path of length three with internal vertices outside
T, so $d_T (x, z)\geq 5$. For any such pair of lists, there is at most one conflict edge. A common
list member cannot be an end of a conflict, since this would give a triangle. Two conflict
edges with a common end would give a four-cycle through a list owner. Two disjoint conflict
edges would give a six-cycle through both owners.

Form a graph on $V(T)$ by joining pairs at tree distance at least five. On $\{c, e, f, g\}$ and its
primed copy it consists of $K_{4,4}$ and the two additional edges $cg, c'g'$. Orient $K_{4,4}$ by an Euler tour, giving each vertex indegree two, and orient the two additional edges arbitrarily. Direct
all other edges toward their endpoint among $o, a, b, d$ or their primed copies. Indeed, $o$ has no
such edge and a, b, d have one each, all to $g'$ in the other copy. The same holds with primes
interchanged. The resulting bounds for either copy are
\[
\begin{array}{c|cccccccc}
x & o & a & b & c & d & e & f & g \\
\hline
5 - d_T(x) & 1 & 4 & 3 & 4 & 2 & 4 & 3 & 4 \\
\text{maximum indegree} & 0 & 1 & 1 & 3 & 1 & 2 & 2 & 3
\end{array}
\]

For each oriented edge delete the endpoint of its conflict from the head’s list, if a conflict
exists. Each list loses at most its indegree and started with at least $5-d_T(x)$ elements.
Choose a surviving element from every list. The set of chosen vertices is independent, and
repeated choices of one vertex are harmless. Give this set color one and shift the colors on $T$
up by one. This gives a six-color certificate.
\end{proof}



\noindent {\bf Declaration of generative AI use} 

\vspace{2mm} The authors used ChatGPT (OpenAI) to assist in developing the mathematical arguments
and in drafting and editing the manuscript. The authors are responsible for the content of
the manuscript.

\end{document}